\documentclass[preprint,12pt]{elsarticle}
\usepackage[margin=1in]{geometry}
\usepackage{amsmath,amssymb,amsthm,mathtools}
\usepackage[hidelinks]{hyperref}
\usepackage{enumitem}

\journal{Journal of Differential Equations}

\newtheorem{theorem}{Theorem}[section]
\newtheorem{lemma}[theorem]{Lemma}
\newtheorem{proposition}[theorem]{Proposition}
\newtheorem{remark}[theorem]{Remark}

\newcommand{\PP}{\mathsf P}
\newcommand{\JJ}{\mathsf J}
\newcommand{\RR}{\mathbb R}
\newcommand{\UU}{\mathsf U}
\newcommand{\EE}{\mathbb E}
\newcommand{\Prob}{\mathbb P}
\newcommand{\cC}{\mathcal C}
\newcommand{\norm}[1]{\left\lVert #1\right\rVert}

\begin{document}
\begin{frontmatter}

\title{Moderate Deviations for Stochastic Reaction--Diffusion Equations on Thin Product Graph Channels with Non-Trace-Class Noise}
\tnotetext[Supported]{This work was supported by the National Natural Science Foundation of China (Grant No. 12371198) and the Hunan Provincial Natural Science Foundation of China (Grant No. 2026JJ50360).}
\author{Fang Su\texorpdfstring{\corref{cor1}}{}}
\author{Xiaoxuan Zhou}
\cortext[cor1]{Corresponding author. Email: sufang0215@163.com}
\address{College of Science, National University of Defense Technology, Changsha, Hunan 410073, P.R. China}

\begin{abstract}
We prove a moderate deviation principle in the continuous $L^2$ path space for a stochastic reaction--diffusion equation on a product thickening of a compact metric graph. The additive noise has a non-trace-class spectral covariance, and the channel width and noise intensity may tend to zero along arbitrary joint schedules. For logarithmic noise multipliers of order $[\log(e+x)]^{-\gamma}$, we establish a stochastic convolution bound uniform in the width throughout the range $\gamma>\tfrac12$. This is the exact range for the convolution to take values in $L^2$ at positive times. The transverse convolution has matching bounds in the $L^p$ norm of continuous paths, of order $\delta^{1/2}[\log(e+\delta^{-1})]^{1/2-\gamma}$ for each finite $p\ge2$. With a globally Lipschitz reaction and a Lipschitz derivative, the convolution bound and the exact invariance of the graph subspace give a quantitative approximation by the graph control equation. We obtain a linear error bound for bounded Lipschitz Laplace functionals, prove $\Gamma$-convergence of the quadratic actions, and identify the initial layer for transverse perturbations.
\end{abstract}

\end{frontmatter}
\thispagestyle{plain}

\section{Introduction}

Let $\Gamma$ be a compact connected metric graph with finitely many edges of positive length and at least one edge. Put $D=\Gamma\times(0,1)$, $H=L^2(D,dq\,dy)$ and $H_\Gamma=L^2(\Gamma,dq)$, where $dq$ is graph arclength. Set $(\JJ f)(q,y)=f(q)$ for $f\in H_\Gamma$. For $T>0$ and $\epsilon,\delta>0$, we study the equation on $[0,T]$
\begin{equation}\label{eq:main}
\begin{cases}
du^{\epsilon,\delta}(t)=\big[A_\delta u^{\epsilon,\delta}(t)+b(u^{\epsilon,\delta}(t))\big]dt+\sqrt{\epsilon}\,B_\delta\,dW(t),\\
u^{\epsilon,\delta}(0)=\JJ u_0
\end{cases}
\end{equation}
The product channel of width $\delta$ consists of strips glued at graph vertices, with the transverse coordinates identified. The change of variables $Y=\delta y$ sends the normalized measure $\delta^{-1}dq\,dY$ to $dq\,dy$ and the strip Laplacian to $A_\delta=\partial_{xx}+\delta^{-2}\partial_{yy}$. We impose Neumann conditions at $y=0,1$ and continuity and Kirchhoff flux conditions in the graph coordinate for almost every $y$. We specify the noise on the fixed reference space: $W$ is cylindrical on $H$, and
\[
B_\delta=\chi(I-A_\delta),
\]
where $\chi:[1,\infty)\to(0,\infty)$ is Borel measurable. We consider either the power-law regime, with $0<\beta\le1$ and constants $0<c_\chi\le C_\chi<\infty$ such that
\[
c_\chi x^{-\beta/2}\le \chi(x)\le C_\chi x^{-\beta/2},\qquad x\ge1.
\]
Alternatively, assume the logarithmically smoothed regime with $\beta=0$, a fixed $\gamma>\tfrac12$, and
\[
c_\chi[\log(e+x)]^{-\gamma}\le \chi(x)\le C_\chi[\log(e+x)]^{-\gamma},\qquad x\ge1.
\]
The covariance $Q_\delta=B_\delta B_\delta^*=[\chi(I-A_\delta)]^2$ is not trace class in the two-dimensional prelimit in either regime. We interpret \eqref{eq:main} in the mild sense; the stochastic convolution has continuous $H$-valued paths under both sets of assumptions. We assume $u_0\in H_\Gamma$ and $b\in C^1(\mathbb R)$ with bounded derivative, while $b'$ is globally Lipschitz.

The graph limit is the Kirchhoff reaction--diffusion equation
\begin{equation}\label{eq:limit}
\partial_t\bar u=\Delta_\Gamma\bar u+b(\bar u),\qquad \bar u(0)=u_0.
\end{equation}
Here $\Delta_\Gamma$ is the Kirchhoff Laplacian. The semigroup intertwines with $\JJ$, and the pointwise reaction preserves functions constant in $y$. Thus $\JJ\bar u$ is the deterministic channel solution for every $\delta$. For an arbitrary schedule $\delta_\epsilon\to0$ as $\epsilon\to0$, choose $\lambda_\epsilon\to\infty$ such that
\begin{equation}\label{eq:scale}
r_\epsilon:=\sqrt{\epsilon}\lambda_\epsilon\longrightarrow0.
\end{equation}
We study
\[
X^\epsilon=\frac{u^{\epsilon,\delta_\epsilon}-\JJ\bar u}{r_\epsilon}
\quad\text{in }\cC([0,T];H),
\]
and prove a moderate deviation principle (MDP) with speed $\lambda_\epsilon^2$. Its rate function is finite only for paths constant in the transverse coordinate and is determined by a linearized graph equation driven by averaged controls.

For stochastic reaction--diffusion equations, MDPs are available with multiplicative noise and for slow--fast systems \cite{WangZhang2015,GasteratosSalinsSpiliopoulos2023}. The analysis of importance sampling in \cite{GasteratosSalinsSpiliopoulos2024} gives an MDP near a stable equilibrium for a one-dimensional equation with additive noise and dissipative polynomial reaction.

Cerrai and Freidlin \cite{CerraiFreidlin2017} establish convergence from planar narrow domains to graph SPDEs. Cerrai and Hsu \cite[Theorem~4.2]{CerraiHsu2026} prove a joint narrow-channel and small-noise large deviation principle on intervals separated from time zero. Their result uses a nonlinear graph control equation and an additive noise coefficient whose eigenvalues $(\mu_k)$ satisfy $\sum_{k\ge1}\mu_k^r<\infty$ for some $r\in(2,\infty)$ (their Hypothesis~2). Cui and Sheng \cite[Theorems~3.3--3.5]{CuiSheng2025} prove large and moderate deviation principles on graphs and a large deviation principle for an associated multiscale equation. They identify the quantitative approximation at the moderate scale as an open problem for their prelimit equation. Our setting uses a product channel with an additive covariance given by the width-dependent generator. Exact invariance removes any deterministic centering error, and the transverse spectral gap governs the remaining channel modes.

For the logarithmic multiplier, at any fixed width, the criterion for the stochastic convolution to be $H$-valued at a positive time follows from the trace of its time-integrated covariance. Sample continuity of Hilbert-valued Ornstein--Uhlenbeck processes is treated in the classical theory \cite[Section~4]{CsakiCsorgoShao1992}. We obtain a bound in the continuous path norm uniform in $0<\delta\le1$ for every $\gamma>\tfrac12$, together with a transverse bound of order $\delta^{1/2}[\log(e+\delta^{-1})]^{1/2-\gamma}$ and a matching lower bound at each positive time. The logarithmic coefficient belongs to no finite Schatten class, since even its restriction to the graph subspace has singular values comparable to $[\log(e+1+k^2)]^{-\gamma}$.

The convolution estimates enter a controlled approximation with error bounded by a constant times $\delta_\epsilon+r_\epsilon+\lambda_\epsilon^{-1}$ on sets of bounded expected control energy. The transverse spectral gap bounds the channel modes, and graph heat smoothing controls the averaged Taylor remainder in the continuous $L^2$ path norm. This estimate gives the joint moderate deviation principle without a relation between $\delta_\epsilon$ and $r_\epsilon$, and yields a Laplace error of the same order for each bounded Lipschitz payoff. We also identify the $\Gamma$-limit of the quadratic actions and describe the initial layer for perturbations of size $r_\epsilon$.

\section{Preliminaries}

We record the product decomposition of the diffusion operator and the standing assumptions used in the deviation analysis.

Let $E$ be the finite edge set of $\Gamma$, with each edge $e$ identified with an interval of length $L_e>0$. Define the cross-sectional average $\mathcal A:H\to H_\Gamma$ and projection $\PP:H\to H$ by
\[
(\mathcal A h)(q)=\int_0^1h(q,y)\,dy,\qquad (\PP h)(q,y)=(\JJ\mathcal A h)(q,y),\quad q\in\Gamma.
\]
The lift $\JJ$ is isometric and $\mathcal A=\JJ^*$, so $\PP$ is the orthogonal projection onto cross-sectionally constant functions. We identify $\PP H$ with $H_\Gamma$ when convenient. Let $V$ be the subspace of $\bigoplus_{e\in E}H^1((0,L_e)\times(0,1))$ consisting of edgewise functions whose traces agree across all edges incident to each graph vertex, for almost every transverse coordinate. Define the closed form
\begin{equation}\label{eq:form}
\mathfrak a_\delta(u,v)=\sum_{e\in E}\int_0^{L_e}\int_0^1
\left(\partial_xu_e\,\partial_xv_e+\delta^{-2}\partial_yu_e\,\partial_yv_e\right)dy\,dx,
\qquad u,v\in V.
\end{equation}
Let $A_\delta\le0$ be the self-adjoint operator associated with $\mathfrak a_\delta$. Thus $u\in D(A_\delta)$ if $u\in V$ and there exists $f\in H$ such that $\mathfrak a_\delta(u,v)=\langle f,v\rangle_H$ for all $v\in V$. In this case $-A_\delta u=f$. Let $\bar A=\Delta_\Gamma$ be the Kirchhoff Laplacian on $H_\Gamma$, and write $S_\delta(t)=e^{tA_\delta}$ and $\bar S(t)=e^{t\bar A}$.

The graph form domain embeds compactly in $H_\Gamma$ by the compact Sobolev embedding on the finitely many edges. Let $(\phi_k)_{k\ge0}$ be a real orthonormal eigenbasis of $-\bar A$, with eigenvalues $(\lambda_k)_{k\ge0}$ in increasing order and counted with multiplicity. Let $(a_n)_{n\ge0}$ be the orthonormal Neumann cosine basis on $(0,1)$, with $a_0=1$ and eigenvalues $\pi^2n^2$. Each $\phi_k\otimes a_n$ belongs to $V$ by continuity of $\phi_k$ at graph vertices. For $v\in V$, the slice $v(\cdot,y)$ belongs to the Kirchhoff form domain for almost every $y$. Integration by parts in the graph coordinate against this slice produces no vertex term, since the incident traces of $v$ coincide and the outgoing derivatives of $\phi_k$ sum to zero. Integration by parts in $y$ produces no boundary term because $a_n'(0)=a_n'(1)=0$. Applying the two identities in \eqref{eq:form} gives
\begin{equation}\label{eq:product-spectrum}
\mathfrak a_\delta(\phi_k\otimes a_n,v)
=\nu_{k,n}^\delta\langle\phi_k\otimes a_n,v\rangle_H,\qquad
\nu_{k,n}^\delta=\lambda_k+\pi^2n^2\delta^{-2},\quad v\in V.
\end{equation}
The products form an orthonormal basis of $H$, so \eqref{eq:product-spectrum} identifies the full spectrum with multiplicity. The $n=0$ modes span $\PP H$. Since the eigenvalues on these modes are independent of $\delta$, the semigroup identities are

\begin{equation}\label{eq:semigroup}
\begin{aligned}
S_\delta(t)\JJ&=\JJ\bar S(t),\qquad
\mathcal A S_\delta(t)=\bar S(t)\mathcal A,\\
S_\delta(t)\PP&=\PP S_\delta(t).
\end{aligned}
\end{equation}
The same intertwining relation and the spectral calculus give
\begin{equation}\label{eq:noise-intertwining}
B_\delta\JJ=\JJ\chi(I-\bar A),
\qquad
\mathcal A B_\delta=\chi(I-\bar A)\mathcal A=:\bar B_\chi.
\end{equation}
We impose the following assumptions.
\begin{enumerate}[label=(A\arabic*)]
\item $b\in C^1(\RR)$, $\norm{b'}_\infty<\infty$, and $b'$ is globally Lipschitz.
\item Set $\UU=H$. The process $W$ is a cylindrical Wiener process on $H$ and $\chi$ satisfies one of the two spectral bounds in the introduction. The operators $B_\delta$ and $\bar B_\chi$ are related by \eqref{eq:noise-intertwining}.
\item $u_0\in H_\Gamma$, and the initial condition in \eqref{eq:main} is the well-prepared lift $\JJ u_0$.
\end{enumerate}

Throughout, constants may depend on the fixed graph $\Gamma$, the time horizon $T$, the reaction $b$, the noise parameters $\beta,c_\chi,C_\chi$ and $\gamma$ in the logarithmically smoothed regime, the factorization exponents when relevant, and any displayed control bound. They are independent of $\epsilon$ and $\delta$ unless stated otherwise. In the logarithmically smoothed regime, a constant written below without an explicit $\gamma$, such as $C_{T,\Gamma,b,\beta,\chi}$, is understood to also depend on $\gamma$.

The mild solution of \eqref{eq:main} is well defined in $L^p(\Omega;\cC([0,T];H))$ for every finite $p$ by the stochastic-convolution estimate proved below and the standard theory of semilinear stochastic evolution equations \cite{DaPratoZabczyk2014}. We use the moderate-deviation scale \eqref{eq:scale}. For $v\in L^2(0,T;H)$, let $z^v$ solve
\begin{equation}\label{eq:skeleton}
\begin{cases}
\partial_t z^v=\bar A z^v+b'(\bar u)z^v+\bar B_\chi v(t),\\
z^v(0)=0,
\end{cases}
\end{equation}
where $\bar B_\chi=\chi(I-\bar A)\mathcal A$ is bounded and compact from $H$ to $H_\Gamma$.
Since $\mathcal A=\JJ^*$ is a coisometry, the rate function is equivalently obtained by minimizing over graph controls $w\in L^2(0,T;H_\Gamma)$ with forcing $\chi(I-\bar A)w$ and cost $\frac12\int_0^T\norm{w(s)}_{H_\Gamma}^2ds$.

For a predictable control $v_\epsilon\in L^2(0,T;H)$, let $u^{\epsilon,\delta_\epsilon,v_\epsilon}$ be the mild solution of
\begin{equation}\label{eq:controlled}
\begin{aligned}
du^{\epsilon,\delta_\epsilon,v_\epsilon}
&=\left[A_{\delta_\epsilon}u^{\epsilon,\delta_\epsilon,v_\epsilon}
+b(u^{\epsilon,\delta_\epsilon,v_\epsilon})
+r_\epsilon B_{\delta_\epsilon}v_\epsilon\right]dt
 +\sqrt{\epsilon}B_{\delta_\epsilon}\,dW,\\
u^{\epsilon,\delta_\epsilon,v_\epsilon}(0)&=\JJ u_0.
\end{aligned}
\end{equation}
Set $X^{\epsilon,v_\epsilon}=(u^{\epsilon,\delta_\epsilon,v_\epsilon}-\JJ\bar u)/r_\epsilon$, and write $z^{v_\epsilon}$ for the pathwise solution of \eqref{eq:skeleton} with control $v_\epsilon$.

\section{Main results}

\begin{theorem}\label{thm:mdp}
Assume (A1)--(A3), and let $\epsilon\to0$, $\delta_\epsilon\to0$ and $\lambda_\epsilon\to\infty$ satisfy \eqref{eq:scale}. Then the family $\{X^\epsilon\}_{\epsilon>0}$ satisfies a moderate deviation principle on $\cC([0,T];H)$ with speed $\lambda_\epsilon^2$ and good rate function
\begin{equation}\label{eq:rate}
I(h)=\inf\left\{\frac12\int_0^T\norm{v(t)}_{\UU}^2\,dt:
h=\JJ z^v\text{ in }\cC([0,T];H)\right\},
\end{equation}
where the infimum over an empty set is $+\infty$.
Moreover, there is $C_{T,\Gamma,b,\beta,\chi}<\infty$ such that, for every $N<\infty$, every $\epsilon$ with $\delta_\epsilon\le1$ and $\lambda_\epsilon\ge1$, and every predictable control satisfying $\EE\int_0^T\norm{v_\epsilon(s)}_H^2ds\le N$,
\begin{equation}\label{eq:main-controlled-error}
\mathbb E\norm{X^{\epsilon,v_\epsilon}-\JJ z^{v_\epsilon}}_{\cC([0,T];H)}
\le C_{T,\Gamma,b,\beta,\chi}
\left((1+\sqrt N)\delta_\epsilon+(1+N)r_\epsilon+\lambda_\epsilon^{-1}\right).
\end{equation}
If $0<\beta\le1$, then, for each $\eta\in(0,\beta)$, the transverse component satisfies the sharper estimate
\begin{equation}\label{eq:main-transverse-error}
\mathbb E\norm{(I-\PP)X^{\epsilon,v_\epsilon}}_{\cC([0,T];H)}
\le C_{T,\Gamma,b,\beta,\chi,\eta}
\left((1+\sqrt N)\delta_\epsilon+\lambda_\epsilon^{-1}\delta_\epsilon^{1/2+\eta}\right).
\end{equation}
If $\beta=0$ and $\gamma>\tfrac12$, the corresponding estimate is
\begin{equation}\label{eq:main-transverse-log-error}
\mathbb E\norm{(I-\PP)X^{\epsilon,v_\epsilon}}_{\cC([0,T];H)}
\le C_{T,\Gamma,b,\chi,\gamma}
\left((1+\sqrt N)\delta_\epsilon+
\lambda_\epsilon^{-1}\delta_\epsilon^{1/2}
\bigl[\log(e+\delta_\epsilon^{-1})\bigr]^{1/2-\gamma}\right).
\end{equation}
\end{theorem}

Set $\rho_\epsilon=\delta_\epsilon+r_\epsilon+\lambda_\epsilon^{-1}$. For a bounded Lipschitz function $F:\cC([0,T];H)\to\mathbb R$, define
\[
\Lambda_\epsilon(F)=-\lambda_\epsilon^{-2}\log\mathbb E
\exp\{-\lambda_\epsilon^2F(X^\epsilon)\},\qquad
\Lambda(F)=\inf_{v\in L^2(0,T;\UU)}
\left\{\frac12\norm{v}_{L^2(0,T;\UU)}^2+F(\JJ z^v)\right\}.
\]
By \eqref{eq:rate}, $\Lambda(F)=\inf_{h\in\cC([0,T];H)}\{F(h)+I(h)\}$.
The next result quantifies the Laplace-principle convergence.

\begin{theorem}\label{thm:quantitative-laplace}
Assume (A1)--(A3), and let $\epsilon\to0$, $\delta_\epsilon\to0$ and $\lambda_\epsilon\to\infty$ satisfy \eqref{eq:scale}. There is $C_{T,\Gamma,b,\beta,\chi}<\infty$ such that, for every bounded Lipschitz function $F$ and all sufficiently small $\epsilon$,
\begin{equation}\label{eq:quantitative-laplace}
\left|\Lambda_\epsilon(F)-\Lambda(F)\right|
\le C_{T,\Gamma,b,\beta,\chi}
\operatorname{Lip}(F)\bigl(1+\operatorname{osc}(F)\bigr)\rho_\epsilon,\qquad
\operatorname{osc}(F)=\sup F-\inf F.
\end{equation}
\end{theorem}

\begin{remark}\label{rem:star}
Set $f=b'(\bar u)z^v+\bar B_\chi v\in L^2(0,T;H_\Gamma)$. For each graph mode with eigenvalue $\lambda_k>0$, the kernel $\lambda_k e^{-\lambda_k t}\mathbf 1_{\{t>0\}}$ has unit $L^1$ norm. Applying Young's inequality to the modal equation with $z^v(0)=0$ and summing the squared bounds gives $\norm{\bar A z^v}_{L^2(0,T;H_\Gamma)}\le\norm{f}_{L^2(0,T;H_\Gamma)}$. Thus $z^v(t)\in D(\bar A)$ for almost every $t$. On a star graph with $d$ edges, the domain conditions give continuity at the central vertex, $\sum_{i=1}^d\partial_{\nu_i}z_i^v(t,0)=0$ there, and the Neumann conditions at the outer vertices, all in the trace sense for almost every $t$.
\end{remark}

In particular, $I(h)<\infty$ implies $h(t)\in\PP H$ for every $t$. The assertion holds for every joint vanishing schedule $\delta_\epsilon\to0$; no condition such as $\delta_\epsilon^\alpha=o(r_\epsilon)$ is needed for the well-prepared product-channel model.

\begin{remark}\label{rem:noise}
Only the cross-sectionally averaged control directions enter the limiting skeleton, through $\bar B_\chi=\chi(I-\bar A)\mathcal A$. The mean-zero noise modes are smoothed by the transverse diffusion; their stochastic contribution to the path-space error is quantified in \eqref{eq:transverse-stochastic} and \eqref{eq:log-transverse-stochastic}.
\end{remark}

\begin{remark}
The graph-limit covariance is also non-trace-class in part of the parameter range. Let $\{\lambda_k\}_{k\ge0}$ be the eigenvalues of $-\bar A$. The min--max comparison used in the proof of Lemma \ref{lem:stoch-conv} gives $1+\lambda_k\asymp 1+k^2$. In the power-law regime,
\[
\operatorname{Tr}\bigl([\chi(I-\bar A)]^2\bigr)
=\sum_{k\ge0}[\chi(1+\lambda_k)]^2<\infty
\quad\Longleftrightarrow\quad \beta>\tfrac12.
\]
Thus when $0<\beta\le\tfrac12$, the graph covariance remains non-trace-class; the $n=0$ part of the factorization estimate below nevertheless gives a continuous $H_\Gamma$-valued graph stochastic convolution. In the logarithmically smoothed regime, $\sum_{k\ge0}[\log(e+1+\lambda_k)]^{-2\gamma}=\infty$ for every finite $\gamma$, so the graph covariance is again non-trace-class, while the block estimate below gives a continuous graph stochastic convolution in the range used here.
\end{remark}

\begin{remark}\label{rem:scope}
The theorem assumes a product thickening with uniform cross-section over a compact finite graph and a globally Lipschitz reaction with Lipschitz derivative. It covers power-law multipliers of order $-\beta/2$, $0<\beta\le1$, and the logarithmically smoothed regime $\beta=0$, $\gamma>\tfrac12$. Genuine space--time white noise (the case $\beta=\gamma=0$), dissipative polynomial reactions in this joint-limit setting, and geometric vertex chambers are not covered.
\end{remark}

For $0<\delta\le1$ and $v\in L^2(0,T;H)$, let $y^{\delta,v}$ be the mild solution of
\begin{equation}\label{eq:prelimit-skeleton}
\begin{cases}
\partial_t y^{\delta,v}=A_\delta y^{\delta,v}
+b'(\JJ\bar u)y^{\delta,v}+B_\delta v(t),\\
y^{\delta,v}(0)=0.
\end{cases}
\end{equation}
This equation is the linear controlled fluctuation equation before taking the thin-channel limit. Define its action functional on $\cC([0,T];H)$ by
\begin{equation}\label{eq:prelimit-rate}
I_\delta(h)=\inf\left\{\frac12\int_0^T\norm{v(t)}_H^2\,dt:
h=y^{\delta,v}\text{ in }\cC([0,T];H)\right\},
\end{equation}
with the infimum over the empty set equal to $+\infty$.

\begin{theorem}\label{thm:action-convergence}
Assume (A1)--(A3). For $0<\delta\le1$ and $h\in\cC([0,T];H)$,
\begin{equation}\label{eq:action-projection}
I(\PP h)\le I_\delta(h),\qquad
I_\delta(h)=I(h)\quad\text{if }h\in\cC([0,T];\PP H),
\end{equation}
where $\PP$ acts pointwise on paths. As $\delta\downarrow0$, the functionals $I_\delta$ $\Gamma$-converge to $I$ for the norm topology of $\cC([0,T];H)$. If $\delta_n\to0$ and $\sup_n I_{\delta_n}(h_n)<\infty$, then $(h_n)$ is relatively compact and all its limit points lie in $\cC([0,T];\PP H)$.
\end{theorem}

\begin{theorem}\label{thm:ill-prepared}
Assume (A1)--(A3), let $\epsilon\to0$, $\delta_\epsilon\to0$ and $\lambda_\epsilon\to\infty$ satisfy \eqref{eq:scale}. Fix $h\in H$ and $\tau\in(0,T)$. Replace the initial condition in \eqref{eq:main} by $u^{\epsilon,\delta_\epsilon}(0)=\JJ u_0+r_\epsilon h$, and define $X_h^\epsilon=(u^{\epsilon,\delta_\epsilon}-\JJ\bar u)/r_\epsilon$. Then $\{X_h^\epsilon|_{[\tau,T]}\}$ satisfies a moderate deviation principle on $\cC([\tau,T];H)$ with speed $\lambda_\epsilon^2$ and good rate function
\[
I_\tau^h(g)=\inf\left\{\frac12\int_0^T\norm{v(s)}_\UU^2ds:
g=(\JJ z^{h,v})|_{[\tau,T]}\right\},
\]
Here $z^{h,v}$ solves \eqref{eq:skeleton} with initial condition $z^{h,v}(0)=\mathcal A h$, and the infimum over the empty set is $+\infty$. The centered process
\[
X_h^\epsilon-S_{\delta_\epsilon}(\cdot)(I-\PP)h
\]
satisfies a moderate deviation principle on $\cC([0,T];H)$ at the same speed with rate $I_0^h$, defined by the same formula with $\tau=0$.
\end{theorem}

Theorem \ref{thm:ill-prepared} separates the persistent graph component of a moderate initial perturbation from its rapidly decaying transverse component. Proposition \ref{prop:initial-layer} shows why the restriction to $[\tau,T]$ is necessary when $h$ has a nonzero transverse part.

\begin{remark}
If $h\in\PP H$, the same proof yields the conclusion of Theorem \ref{thm:ill-prepared} on $\cC([0,T];H)$, with the skeleton initialized at $\mathcal A h$. For general $h$, the proposition below gives the obstruction at time zero.
\end{remark}

\begin{proposition}\label{prop:initial-layer}
Assume (A1)--(A3), let $\epsilon\to0$, $\delta_\epsilon\to0$ and $\lambda_\epsilon\to\infty$ satisfy \eqref{eq:scale}. Let $h\in H$ satisfy $(I-\PP)h\ne0$. In \eqref{eq:main}, replace the initial condition by $u^{\epsilon,\delta_\epsilon}(0)=\JJ u_0+r_\epsilon h$ and set $X_h^\epsilon=(u^{\epsilon,\delta_\epsilon}-\JJ\bar u)/r_\epsilon$. Then the family $\{X_h^\epsilon\}$ is not tight in $\cC([0,T];H)$.
\end{proposition}

\begin{proof}
If the laws were tight as $\epsilon\to0$, a sequence $\epsilon_j\to0$ would have a subsequence along which the laws converge weakly on $\cC([0,T];H)$ to a probability measure $\mu$. Let $X$ be the coordinate process under $\mu$, and fix $\tau\in(0,T)$. Theorem \ref{thm:ill-prepared} gives a moderate deviation principle on $\cC([\tau,T];H)$ with good rate function $I_\tau^h$. The zero-cost path on $[\tau,T]$ is the restriction of
\[
g_0(t)=\JJ z^{h,0}(t),\qquad t\in[0,T],
\]
where $z^{h,0}$ has initial value $\mathcal A h$. For uniqueness, if $I_\tau^h(g)=0$, there are controls $v_n$ with $\norm{v_n}_{L^2}\to0$ and $g=\JJ z^{h,v_n}|_{[\tau,T]}$. Continuity of the skeleton solution map in the strong $L^2$ topology gives $g=g_0$. For each $\eta>0$, the closed set
\[
F_{\tau,\eta}=\left\{g:\norm{g-g_0}_{\cC([\tau,T];H)}\ge\eta\right\}
\]
does not contain the minimizer. Goodness gives $\inf_{F_{\tau,\eta}}I_\tau^h>0$, and the moderate deviation upper bound implies
\[
\Prob\left(\norm{X_h^\epsilon-g_0}_{\cC([\tau,T];H)}\ge\eta\right)\longrightarrow0.
\]
The restriction maps are continuous. Hence, for any sequence $\tau_m\downarrow0$, the weak limit satisfies $X=g_0$ on each $[\tau_m,T]$ almost surely, and therefore $X(t)=g_0(t)$ for all $t>0$ almost surely. Since $X_h^\epsilon(0)=h$, continuity of evaluation at zero gives $X(0)=h$ almost surely. Continuity of $X$ and $g_0$ at zero also gives
\[
X(0)=\lim_{t\downarrow0}g_0(t)=\JJ\mathcal A h=\PP h
\quad\text{almost surely},
\]
contradicting $(I-\PP)h\ne0$.
\end{proof}

\section{Proofs of the main results}

We first prove the quantitative estimate \eqref{eq:main-controlled-error}, which also verifies the weak-convergence condition for the moderate deviation principle. Set
\[
Z_\delta(t)=\int_0^tS_\delta(t-s)B_\delta\,dW(s).
\]
Subtracting the lifted deterministic equation gives
\begin{align}
X^{\epsilon,v_\epsilon}(t)
={}&\int_0^t S_{\delta_\epsilon}(t-s)
\frac{b(\JJ\bar u(s)+r_\epsilon X^{\epsilon,v_\epsilon}(s))-b(\JJ\bar u(s))}{r_\epsilon}\,ds\notag\\
&+\int_0^tS_{\delta_\epsilon}(t-s)B_{\delta_\epsilon}v_\epsilon(s)\,ds
+\lambda_\epsilon^{-1}Z_{\delta_\epsilon}(t).
\label{eq:Xmild}
\end{align}

\begin{lemma}\label{lem:stoch-conv}
Let $0<\beta\le1$. Then the stochastic convolution
\[
Z_\delta(t)=\int_0^tS_\delta(t-s)\chi(I-A_\delta)\,dW(s)
\]
has a continuous $H$-valued version and, for every finite $p\ge2$,
\[
\sup_{0<\delta\le1}\EE\norm{Z_\delta}_{\cC([0,T];H)}^p<\infty.
\]
\end{lemma}

\begin{proof}
Let $\{\lambda_k\}_{k\ge0}$ be the eigenvalues of $-\bar A$, counted with multiplicity. The min--max principle, comparing the Kirchhoff form domain with the direct sums of edgewise Dirichlet and Neumann form domains, gives
\[
c(1+k^2)\le 1+\lambda_k\le C(1+k^2).
\]
By \eqref{eq:product-spectrum}, for every fixed $\delta>0$,
\[
\sum_{k,n\ge0}\bigl[\chi(1+\nu_{k,n}^\delta)\bigr]^2=\infty
\qquad\text{when }0<\beta\le1,
\]
because the summand is comparable, up to constants depending on $\delta$, to $(1+k^2+n^2)^{-\beta}$ and the two-dimensional lattice sum diverges. This proves that $Q_\delta$ is not trace class.

Fix $\alpha\in(0,\beta/2)$ and set $p_0=1+\beta-2\alpha>1$. For $t>0$, the operator $S_\delta(t)B_\delta$ is Hilbert--Schmidt. Its squared Hilbert--Schmidt norm, denoted by $\norm{S_\delta(t)B_\delta}_{L_2(H)}^2$, is
\[
\sum_{k,n\ge0}e^{-2\nu_{k,n}^\delta t}\bigl[\chi(1+\nu_{k,n}^\delta)\bigr]^2.
\]
Consequently,
\[
\begin{aligned}
\sup_{0<\delta\le1}\int_0^Tt^{-2\alpha}\norm{S_\delta(t)B_\delta}_{L_2(H)}^2\,dt
&\le C_{T,\Gamma,\alpha,\beta,\chi}\sup_{0<\delta\le1}
\sum_{k,n\ge0}(1+\nu_{k,n}^\delta)^{-p_0}\\
&\le C_{T,\Gamma,\alpha,\beta,\chi}\sum_{k,n\ge0}(1+k^2+n^2)^{-p_0}<\infty.
\end{aligned}
\]
Here we used
\[
\int_0^Tt^{-2\alpha}e^{-2\nu t}\,dt
\le C_{T,\alpha}(1+\nu)^{2\alpha-1},\qquad \nu\ge0,
\]
and $\nu_{k,n}^\delta\ge \lambda_k+\pi^2n^2$. The last lattice sum is finite because $p_0>1$.

For $t\in[0,T]$, define
\[
Y_{\delta,\alpha}(t)=\int_0^t(t-s)^{-\alpha}S_\delta(t-s)B_\delta\,dW(s).
\]
The preceding integral bound and It\^o's isometry give
\[
\sup_{\delta\le1,\ t\le T}\mathbb E\norm{Y_{\delta,\alpha}(t)}_H^2
=\sup_{\delta\le1,\ t\le T}\int_0^t s^{-2\alpha}\norm{S_\delta(s)B_\delta}_{L_2(H)}^2\,ds
\le C_{T,\Gamma,\alpha,\beta,\chi}.
\]
Each $Y_{\delta,\alpha}(t)$ is a centered Gaussian variable in $H$. For every $q\ge2$, the Gaussian moment inequality \cite{Ledoux2001} therefore gives
\[
\sup_{\delta\le1,\ t\le T}\mathbb E\norm{Y_{\delta,\alpha}(t)}_H^q
\le C_q C_{T,\Gamma,\alpha,\beta,\chi}^{q/2},
\qquad
\sup_{\delta\le1}\mathbb E\norm{Y_{\delta,\alpha}}_{L^q(0,T;H)}^q<\infty.
\]
Choose $q>\max\{p,1/\alpha\}$ and let $q'=q/(q-1)$. The factorization identity is
\[
Z_\delta(t)=\frac{\sin(\pi\alpha)}{\pi}
\int_0^t(t-s)^{\alpha-1}S_\delta(t-s)Y_{\delta,\alpha}(s)\,ds.
\]

For fixed $t$, the semigroup property and contraction bound give
\[
\begin{aligned}
&\int_0^t (t-s)^{\alpha-1}
\left(\int_0^s (s-r)^{-2\alpha}
\norm{S_\delta(t-r)B_\delta}_{L_2(H)}^2\,dr\right)^{1/2}ds\\
&\qquad\le \frac{t^\alpha}{\alpha}
\left(\int_0^T u^{-2\alpha}\norm{S_\delta(u)B_\delta}_{L_2(H)}^2\,du\right)^{1/2}<\infty.
\end{aligned}
\]
Here $S_\delta(t-r)=S_\delta(t-s)S_\delta(s-r)$. This is the integrability condition for stochastic Fubini. After interchanging the integrals, the inner factor $\int_r^t(t-s)^{\alpha-1}(s-r)^{-\alpha}\,ds$ equals $\pi/\sin(\pi\alpha)$, giving the stated identity \cite[Chapter~5]{DaPratoZabczyk2014}.

Since $(\alpha-1)q'>-1$, H\"older's inequality and $\norm{S_\delta(t)}_{H\to H}\le1$ yield
\[
\sup_{t\le T}\norm{Z_\delta(t)}_H
\le C_{\alpha,q,T}\norm{Y_{\delta,\alpha}}_{L^q(0,T;H)}.
\]
The convolution map in the right-hand side is continuous from $L^q(0,T;H)$ to $\cC([0,T];H)$: Hölder's inequality controls its norm, and translation continuity of the kernel $(t-s)^{\alpha-1}$ in $L^{q'}$ together with strong continuity of $S_\delta$ gives continuity in $t$. Thus the factorization defines a continuous version of $Z_\delta$, and its $q$-moment is bounded uniformly in $\delta$. Taking $q\ge p$ proves the asserted $p$-moment bound.
The same factorization gives a quantitative estimate on the transverse modes. Fix $\eta\in(0,\beta)$ and set $\alpha_\eta=(\beta-\eta)/2$, so $1+\beta-2\alpha_\eta=1+\eta$. Since $I-\PP$ selects the modes with transverse index $n\ge1$, the graph eigenvalue estimate and the comparison $\nu_{k,n}^\delta\asymp 1+k^2+n^2\delta^{-2}$ imply
\[
\begin{aligned}
\int_0^T t^{-2\alpha_\eta}
\norm{S_\delta(t)(I-\PP)B_\delta}_{L_2(H)}^2\,dt
&\le C\sum_{k\ge0,n\ge1}
\bigl(1+k^2+n^2\delta^{-2}\bigr)^{-1-\eta}\\
&\le C_{\Gamma,\eta}\delta^{1+2\eta}.
\end{aligned}
\]
For the last inequality, summing first over $k$ bounds the inner sum by $C_\eta(n/\delta)^{-1-2\eta}$; the remaining series $\sum_{n\ge1}n^{-1-2\eta}$ converges. For a given finite $p\ge2$, choose $q>\max\{p,1/\alpha_\eta\}$. The Gaussian moment inequality and factorization argument above, applied to $(I-\PP)Z_\delta$, then give
\[
\sup_{t\le T}\mathbb E\norm{Y_{\delta,\alpha_\eta}^{\perp}(t)}_H^2
\le C\delta^{1+2\eta},\qquad
\mathbb E\norm{Y_{\delta,\alpha_\eta}^{\perp}}_{L^q(0,T;H)}^q
\le C_q\delta^{q(1/2+\eta)},
\]
where
\[
Y_{\delta,\alpha_\eta}^{\perp}(t)
=\int_0^t(t-s)^{-\alpha_\eta}
S_\delta(t-s)(I-\PP)B_\delta\,dW(s).
\]
The factorization bound from above controls the $\cC([0,T];H)$ norm by this $L^q$ norm, and $q>p$ then gives the asserted $L^p(\Omega;\cC([0,T];H))$ estimate.
\begin{equation}\label{eq:transverse-stochastic}
\norm{(I-\PP)Z_\delta}_{L^p(\Omega;\cC([0,T];H))}
\le C_{p,T,\Gamma,\beta,\chi,\eta}\delta^{1/2+\eta}.
\end{equation}
\end{proof}

We estimate the logarithmic convolution block by block, with the Hilbert norm taken before the time supremum. For related maximal inequalities for Hilbert-valued Ornstein--Uhlenbeck processes, see \cite{CsakiCsorgoShao1992}.

\begin{lemma}\label{lem:log-stoch-conv}
Suppose $\chi(x)\asymp[\log(e+x)]^{-\gamma}$ for $x\ge1$ and $\gamma\ge0$. If $\gamma>\tfrac12$, then $Z_\delta$ has a continuous $H$-valued version and, for each finite $p\ge2$,
\[
\sup_{0<\delta\le1}\norm{Z_\delta}_{L^p(\Omega;\cC([0,T];H))}<\infty.
\]
For every finite $p\ge2$ and $t_*\in(0,T]$ there are constants $c,C>0$, independent of $\delta\in(0,1]$, such that
\begin{equation}\label{eq:log-transverse-stochastic}
\begin{aligned}
c\,\delta^{1/2}\bigl[\log(e+\delta^{-1})\bigr]^{1/2-\gamma}
&\le \norm{(I-\PP)Z_\delta(t_*)}_{L^2(\Omega;H)}\\
&\le \norm{(I-\PP)Z_\delta}_{L^p(\Omega;\cC([0,T];H))}
\le C\,\delta^{1/2}\bigl[\log(e+\delta^{-1})\bigr]^{1/2-\gamma}.
\end{aligned}
\end{equation}
If $0\le\gamma\le\tfrac12$, the spectral series at every fixed $t_*>0$ fails to define an $H$-valued random variable for any $0<\delta\le1$.
\end{lemma}

\begin{proof}
In \eqref{eq:product-spectrum}, the modes with $n=0$ already give $\operatorname{Tr}(Q_\delta)=\infty$, since $1+\lambda_k\asymp 1+k^2$ and the logarithmic weights are not summable over $k$.

Fix $\delta\in(0,1]$. For each $m\ge0$, let $P_m^\delta$ be the projection onto the modes with $2^m\le 1+\nu_{k,n}^\delta<2^{m+1}$. We use $P_{m,\perp}^\delta=(I-\PP)P_m^\delta$ for the transverse modes in that block. Write $d_m^\delta$ and $d_{m,\perp}^\delta$ for their respective ranks. Since $\#\{k:\lambda_k\le R\}\le C_\Gamma R^{1/2}$ and $\#\{n\ge1:\pi^2 n^2\delta^{-2}\le R\}\le C\delta R^{1/2}$ for $R\ge1$,
\begin{equation}\label{eq:log-block-count}
d_m^\delta\le C_\Gamma(2^{m/2}+\delta 2^m),\qquad
d_{m,\perp}^\delta\le C_\Gamma\delta 2^m.
\end{equation}
The transverse ranks vanish for $m<m_\delta:=\lfloor\log_2(1+\pi^2\delta^{-2})\rfloor$.

We first estimate the finite-dimensional convolution on a block. Let $P$ be $P_m^\delta$ or $P_{m,\perp}^\delta$, let $d$ be its rank, and let $Z_P$ be the convolution with noise coefficient $PB_\delta$. For $m\ge1$, set $R=2^m$, $a_m=(1+m)^{-\gamma}$ and $L=-A_\delta|_{PH}$. The eigenvalues of $L$ lie in $[R/2,2R]$ and $\norm{PB_\delta}_{H\to H}\le C a_m$. Partition $[0,T]$ by $0=t_0<\cdots<t_J=T$ with intervals of length at most $R^{-1}$ and $J\le 1+TR$. For $0\le s\le t_{j+1}-t_j$, the block satisfies
\[
Z_P(t_j+s)=e^{-sL}\bigl(Z_P(t_j)+M_j(s)\bigr),
\qquad M_j(s)=\int_{t_j}^{t_j+s} e^{(u-t_j)L}PB_\delta\,dW(u).
\]
The covariance of $Z_P(t_j)$ has operator norm at most $C a_m^2/R$, by integration of $e^{-2sL}$. The terminal covariance of $M_j$ has the same bound because $\norm{e^{(u-t_j)L}}\le e^2$ and the interval has length at most $R^{-1}$. Each covariance has trace at most $C d a_m^2/R$.

For a centered Gaussian vector $G$ with covariance $\Sigma$, Gaussian concentration of the norm gives
\[
\norm{G}_{L^q(\Omega;H)}
\le (\operatorname{Tr}\Sigma)^{1/2}+C\sqrt{q}\,\norm{\Sigma}^{1/2},
\qquad q\ge2.
\]
Indeed, write $G=\Sigma^{1/2}g$ for a standard Gaussian vector $g$ and use the Lipschitz constant $\norm{\Sigma}^{1/2}$ of $g\mapsto\norm{\Sigma^{1/2}g}_H$ \cite{Ledoux2001}. Doob's $L^q$ inequality for the submartingale $\norm{M_j(s)}_H$ bounds its supremum by $q/(q-1)$ times the terminal $L^q$ norm. Taking the maximum over the intervals costs a factor at most $J^{1/q}$. Choose $q=\max\{p,2,\log(2J)\}$. Then $J^{1/q}\le e$ and $q\le C_{p,T}(1+m)$. The contraction of $e^{-sL}$ now gives
\begin{equation}\label{eq:log-block-max}
\norm{Z_P}_{L^p(\Omega;\cC([0,T];H))}^2
\le C_{p,T,\chi,\gamma}(1+m)^{-2\gamma}2^{-m}\bigl(d+1+m\bigr).
\end{equation}
The block $m=0$ has bounded rank, uniformly in $\delta$, and contains only $n=0$. The same finite-dimensional martingale representation on $[0,T]$, with $\norm{e^{sL}}\le e^T$, gives a uniform $L^p$ bound for this block.

For any finite set of blocks, orthogonality gives a bound on the square of the supremum norm by the sum of the squared individual suprema. Applying the triangle inequality in $L^{p/2}(\Omega)$ and using \eqref{eq:log-block-count}--\eqref{eq:log-block-max}, the squared $L^p$ path norm for a tail of full blocks is bounded by
\[
C\sum_{m\ge M}(1+m)^{-2\gamma}
\bigl(2^{-m/2}+\delta+(1+m)2^{-m}\bigr).
\]
This tends to zero uniformly for $0<\delta\le1$ as $M\to\infty$ when $\gamma>\tfrac12$. The partial sums converge in $L^p(\Omega;\cC([0,T];H))$ and their coordinates identify the limit as the stochastic convolution. For transverse blocks, the corresponding bound is
\[
C\sum_{m\ge m_\delta}(1+m)^{-2\gamma}\bigl(\delta+(1+m)2^{-m}\bigr)
\le C\delta(1+m_\delta)^{1-2\gamma}.
\]
In the last step the first term is summed by integral comparison and the second is bounded by $C2^{-m_\delta}(1+m_\delta)^{1-2\gamma}$, with $2^{-m_\delta}\le C\delta^2$. Since $1+m_\delta\asymp\log(e+\delta^{-1})$, this proves the upper bound in \eqref{eq:log-transverse-stochastic}.

For the lower bound, the variance at $t_*$ of a transverse mode $(k,n)$ is
\[
\sigma_{k,n}^2=
\chi(1+\nu_{k,n}^\delta)^2
\frac{1-e^{-2t_*\nu_{k,n}^\delta}}{2\nu_{k,n}^\delta}.
\]
For $n\ge1$ and $0\le k\le\lfloor n/\delta\rfloor$, the comparison $\nu_{k,n}^\delta\asymp (n/\delta)^2$ has constants independent of $\delta$, and $1-e^{-2t_*\nu_{k,n}^\delta}\ge1-e^{-2t_*\pi^2}$. Summing over these $k$ gives
\begin{equation}\label{eq:log-trace-lower}
\sum_{k\ge0,n\ge1}\sigma_{k,n}^2
\ge c\,\delta\sum_{n\ge1}\frac{1}{n[\log(e+n/\delta)]^{2\gamma}}.
\end{equation}
The comparison $\log(e+n/\delta)\asymp1+\log(\delta^{-1})+\log n$ reduces the series to the integral of $[a+\log x]^{-2\gamma}/x$ over $[1,\infty)$, where $a=1+\log(\delta^{-1})$. With the substitution $y=a+\log x$, this integral equals $a^{1-2\gamma}/(2\gamma-1)$ if $\gamma>\tfrac12$ and diverges otherwise. This proves the lower bound in \eqref{eq:log-transverse-stochastic} for $\gamma>\tfrac12$. For $0\le\gamma\le\tfrac12$, the series on the right-hand side of \eqref{eq:log-trace-lower} diverges. Enumerate the transverse coordinates at $t_*$ as independent centered Gaussians $G_i$ with variances $\sigma_i^2$. The variances are bounded and $\sum_i\sigma_i^2=\infty$, so
\[
\EE\exp\left(-\sum_{i=1}^M G_i^2\right)=
\prod_{i=1}^M(1+2\sigma_i^2)^{-1/2}\longrightarrow0 .
\]
Bounded convergence yields $\sum_i G_i^2=\infty$ almost surely, excluding an $H$-valued version at $t_*$.
\end{proof}

For $h\in H$, write $X_h^{\epsilon,v}$ for the controlled fluctuation with initial condition $\JJ u_0+r_\epsilon h$ in \eqref{eq:controlled}. Its mild equation is \eqref{eq:Xmild} with the term $S_{\delta_\epsilon}(t)h$ added. For a predictable control $v$, write
\[
\mathcal E(v)=\EE\int_0^T\norm{v(s)}_H^2\,ds .
\]

\begin{lemma}\label{lem:uniform}
Assume that $\delta_\epsilon\le1$, $\lambda_\epsilon\ge1$ and $\mathcal E(v)<\infty$. Then
\[
\EE\norm{X_h^{\epsilon,v}}_{\cC([0,T];H)}^2\le C(1+\norm{h}_H^2+\mathcal E(v))
\]
with $C$ independent of $\epsilon$, $h$ and $v$.
\end{lemma}

\begin{proof}
Set $M(t)=\sup_{s\le t}\norm{X_h^{\epsilon,v}(s)}_H$ and $L_b=\norm{b'}_\infty$. The contraction of $S_{\delta_\epsilon}$, the Lipschitz bound on $b$, and Cauchy--Schwarz in time give
\[
M(t)\le \norm{h}_H+C_\chi\sqrt{T}\norm{v}_{L^2(0,T;H)}
+\lambda_\epsilon^{-1}\norm{Z_{\delta_\epsilon}}_{\cC([0,T];H)}
+L_b\int_0^t M(s)\,ds .
\]
Apply Gronwall's inequality pathwise, square the bound, and take expectations. Lemmas \ref{lem:stoch-conv} and \ref{lem:log-stoch-conv} give the required uniform second moment of the convolution.
\end{proof}

\begin{lemma}\label{lem:transverse}
For $F\in L^2(0,T;H)$ and $0<\delta\le1$,
\begin{equation}\label{eq:transverse}
\sup_{t\le T}\left\|\int_0^tS_\delta(t-s)(I-\PP)F(s)\,ds\right\|_H
\le \frac{\delta}{\sqrt{2}\,\pi}\norm{F}_{L^2(0,T;H)}.
\end{equation}
\end{lemma}

\begin{proof}
On each edge, the transverse mean-zero subspace satisfies the Neumann Poincar\'e inequality with first eigenvalue $\pi^2\delta^{-2}$. Hence
\[
\norm{S_\delta(t)(I-\PP)}_{H\to H}\le e^{-\pi^2t/\delta^2}.
\]
Cauchy--Schwarz in time yields \eqref{eq:transverse}.
\end{proof}

\begin{lemma}\label{lem:controlled}
Let $v$ be predictable with $\mathcal E(v)<\infty$, $h\in H$, $\delta_\epsilon\le1$ and $\lambda_\epsilon\ge1$. Put $M_h(v)=1+\norm{h}_H^2+\mathcal E(v)$. In the power-law case, fix $0<\eta<\beta$ and set $\kappa_\delta=\delta^{1/2+\eta}$. In the logarithmic case, put $\kappa_\delta=\delta^{1/2}[\log(e+\delta^{-1})]^{1/2-\gamma}$. Then
\begin{equation}\label{eq:perp}
\EE\norm{(I-\PP)X_h^{\epsilon,v}
-S_{\delta_\epsilon}(\cdot)(I-\PP)h}_{\cC([0,T];H)}
\le C\left(\delta_\epsilon M_h(v)^{1/2}+\lambda_\epsilon^{-1}\kappa_{\delta_\epsilon}\right)
\end{equation}
and
\begin{equation}\label{eq:uniform-error}
\EE\norm{X_h^{\epsilon,v}-S_{\delta_\epsilon}(\cdot)(I-\PP)h-\JJ z^{h,v}}_{\cC([0,T];H)}
\le C\left(\delta_\epsilon M_h(v)^{1/2}
+r_\epsilon M_h(v)+\lambda_\epsilon^{-1}\right).
\end{equation}
The constants are independent of $\epsilon$, $h$ and $v$. The map $v\mapsto z^v$ sends weakly convergent sequences in $L^2(0,T;H)$ to strongly convergent sequences in $\cC([0,T];H_\Gamma)$.
\end{lemma}

\begin{proof}
Write $\delta=\delta_\epsilon$, $r=r_\epsilon$, $\lambda=\lambda_\epsilon$, $X=X_h^{\epsilon,v}$ and $M=M_h(v)$. Set
\[
F(s)=\frac{b(\JJ\bar u(s)+rX(s))-b(\JJ\bar u(s))}{r},
\qquad R(s)=F(s)-b'(\JJ\bar u(s))X(s).
\]
The Lipschitz bound on $b$ and Lemma \ref{lem:uniform} give
\[
\EE\norm{F}_{L^2(0,T;H)}^2
\le T\norm{b'}_\infty^2\,\EE\norm{X}_{\cC([0,T];H)}^2\le CM,
\qquad
\EE\norm{B_\delta v}_{L^2(0,T;H)}^2\le C_\chi^2\mathcal E(v).
\]
Project the mild equation onto $(I-\PP)H$ and subtract its initial term. Applying \eqref{eq:transverse} to $F+B_\delta v$, then using Cauchy--Schwarz and the transverse bounds on the stochastic convolution, gives \eqref{eq:perp}.

The Lipschitz bound on $b'$ gives $|R(s)|\le \tfrac12\operatorname{Lip}(b')r|X(s)|^2$ pointwise. Hence
\[
\norm{\mathcal A R(s)}_{L^1(\Gamma)}
\le \tfrac12\operatorname{Lip}(b')r\norm{X(s)}_H^2.
\]

The Kirchhoff heat semigroup on the compact graph satisfies
\[
\norm{\bar S(t)f}_{L^2(\Gamma)}
\le C_{T,\Gamma}(1+t^{-1/4})\norm{f}_{L^1(\Gamma)},\qquad 0<t\le T.
\]
To verify the bound, the finite-edge Nash inequality is
\[
\norm{f}_{L^2(\Gamma)}^6
\le C_\Gamma\big(\norm{\partial_xf}_{L^2(\Gamma)}^2+\norm{f}_{L^2(\Gamma)}^2\big)
\norm{f}_{L^1(\Gamma)}^4.
\]
It follows by applying the interval Nash inequality on each edge and using $(\sum_e y_e)^3\le |E|^2\sum_e y_e^3$ for $y_e\ge0$. For $f\in L^1(\Gamma)\cap L^2(\Gamma)$ with $f\ne0$, set $u(t)=\bar S(t)f$. The Kirchhoff form is Markovian, since truncation to $[0,1]$ preserves vertex trace matching and lowers the energy. Its semigroup is therefore $L^1$-contractive and gives $\norm{u(t)}_{L^1}\le M_f:=\norm{f}_{L^1}$, while the energy identity gives
\[
\begin{aligned}
Y'(t)&=-2\norm{\partial_xu(t)}_{L^2(\Gamma)}^2,\\
Y(t)&:=\norm{u(t)}_{L^2(\Gamma)}^2.
\end{aligned}
\]
The Nash inequality implies $\norm{\partial_xu(t)}_2^2\ge cM_f^{-4}Y(t)^3-Y(t)$. Hence
\[
Y'(t)\le -2cM_f^{-4}Y(t)^3+2Y(t).
\]
Set $\Theta(t)=Y(t)^{-2}$. Since $Y'(t)\le-2cM_f^{-4}Y(t)^3+2Y(t)$, we have $\Theta'(t)=-2Y(t)^{-3}Y'(t)\ge4cM_f^{-4}-4\Theta(t)$. It follows that $\Theta(t)\ge cM_f^{-4}(1-e^{-4t})$ and hence $Y(t)\le CM_f^2t^{-1/2}$; therefore $\norm{\bar S(t)f}_2\le C_{T,\Gamma}t^{-1/4}\norm{f}_1$, and the bound extends to $L^1$ by density.

The heat estimate and $\int_0^t(1+(t-s)^{-1/4})\,ds\le C_T$ give
\begin{equation}\label{eq:taylor}
\EE\sup_{t\le T}\norm{\int_0^t \bar S(t-s)\mathcal A R(s)\,ds}_{H_\Gamma}
\le C r\,\EE\norm{X}_{\cC([0,T];H)}^2
\le C r M.
\end{equation}
On taking the cross-sectional average of the mild equation, the initial term is $\bar S(t)\mathcal A h$ and the forcing is $\bar B_\chi v$. Both terms coincide with their counterparts in $z^{h,v}$. The difference $d(t)=\mathcal A X(t)-z^{h,v}(t)$ satisfies
\[
d(t)=\int_0^t\bar S(t-s)b'(\bar u(s))d(s)\,ds
+\int_0^t\bar S(t-s)\mathcal A R(s)\,ds
+\lambda^{-1}\mathcal A Z_\delta(t).
\]
Gronwall's inequality, \eqref{eq:taylor}, and the uniform second moment of $Z_\delta$ show that $\EE\norm{d}_{\cC([0,T];H_\Gamma)}\le C(r M+\lambda^{-1})$. The lift is isometric and $\kappa_\delta$ is bounded on $(0,1]$, so \eqref{eq:perp} yields \eqref{eq:uniform-error}.

For the continuity assertion, $\bar B_\chi$ is compact: $\chi(I-\bar A)$ is compact on $H_\Gamma$ because $\bar A$ has compact resolvent and $\chi(x)\to0$ as $x\to\infty$, and $\mathcal A$ is bounded. Let $P_m$ be the spectral projection of $-\bar A$ onto its first $m$ eigenfunctions and set $K_m=P_m\bar B_\chi$. Since $P_m\to I$ strongly and $\bar B_\chi$ is compact, $\norm{K_m-\bar B_\chi}_{H\to H_\Gamma}\to0$. Approximation by $K_m$ reduces compactness of
\[
v\longmapsto\left[t\longmapsto\int_0^t\bar S(t-s)\bar B_\chi v(s)\,ds\right]
\]
to the maps with $K_m$. Fix $m$, let $\norm{v}_{L^2(0,T;H)}\le R$, and put
\[
\Phi_m(v)(t)=\int_0^t\bar S(t-s)K_m v(s)\,ds.
\]
Then $\sup_{t\le T}\norm{\Phi_m(v)(t)}\le\sqrt{T}\norm{K_m}R$. For $\ell>0$ and $t+\ell\le T$, the semigroup property and Cauchy--Schwarz give
\[
\begin{aligned}
\norm{\Phi_m(v)(t+\ell)-\Phi_m(v)(t)}
&\le \sqrt{T}R\sup_{0\le r\le T}\norm{(\bar S(\ell)-I)\bar S(r)K_m}\\
&\quad+\sqrt{\ell}\norm{K_m}R.
\end{aligned}
\]
The range of $K_m$ lies in the finite-dimensional invariant subspace $P_mH_\Gamma$, so the supremum in the first term tends to zero as $\ell\downarrow0$. Thus the image of a bounded $L^2$ ball under $\Phi_m$ is bounded and equicontinuous in $\cC([0,T];H_\Gamma)$; Arzel\`a--Ascoli gives relative compactness. Moreover,
\[
\sup_{\norm{v}_{L^2}\le R}\sup_{t\le T}
\norm{\Phi_m(v)(t)-\Phi(v)(t)}
\le\sqrt{T}R\norm{K_m-\bar B_\chi}\longrightarrow0,
\]
where $\Phi$ is the convolution map with $\bar B_\chi$. Hence $\Phi$ is compact. The linear Volterra equation for $z^v$ has solution map $(I-\mathcal V)^{-1}$, where
\[
(\mathcal V z)(t)=\int_0^t\bar S(t-s)b'(\bar u(s))z(s)\,ds;
\]
Gronwall's inequality shows that this inverse is bounded on $\cC([0,T];H_\Gamma)$. Thus $v_n\rightharpoonup v$ implies $z^{v_n}\to z^v$ strongly in $\cC([0,T];H_\Gamma)$.
\end{proof}

We use a common coordinate space for the weak-convergence argument. Fix an enumeration $(e_i)_{i\ge1}$ of the product basis in \eqref{eq:product-spectrum}, independent of $\delta$. Within this basis write $\nu_i^\delta$ for the eigenvalues of $-A_\delta$ and $q_i^\delta=\chi(1+\nu_i^\delta)$. The Brownian coordinates $\mathbf W=(W_i)_{i\ge1}$ of $W$ take values in $\mathcal W=\prod_{i\ge1}\cC([0,T];\mathbb R)$, with the product topology. For $v\in L^2(0,T;H)$, define
\[
K(v)_i(t)=\int_0^t\langle v(s),e_i\rangle_H\,ds,\qquad
S_N=\left\{v\in L^2(0,T;H):\int_0^T\norm{v(s)}_H^2\,ds\le N\right\}.
\]
We give each ball $S_N$ the weak topology. The coordinate isometry from $H$ to $\ell^2$ preserves this topology and the control energy.

For $w\in\mathcal W$, the finite spectral convolution is defined by the coefficients
\[
q_i^\delta\left(w_i(t)-e^{-\nu_i^\delta t}w_i(0)-\nu_i^\delta\int_0^t e^{-\nu_i^\delta(t-s)}w_i(s)\,ds\right).
\]
For Brownian coordinates these are the stochastic convolution coefficients by integration by parts. Use increasing spectral cutoffs, at block endpoints in the logarithmic case. Lemma \ref{lem:log-stoch-conv} gives convergence of the cutoff sums in $L^2(\Omega;\cC([0,T];H))$. In the power-law case the same convergence follows by applying the factorization estimate to the tails of the weighted Hilbert--Schmidt series in Lemma \ref{lem:stoch-conv}. For each $\delta$ choose a deterministic subsequence with almost sure convergence. Taking its limit where it exists and assigning the zero path elsewhere defines a Borel map $\mathcal Z_\delta:\mathcal W\to\cC([0,T];H)$, since each finite sum is continuous and convergence in the path space is a Borel condition. A shift by $K(v)$ adds the deterministic controlled convolution. Its cutoff tails, for the projection $P$ onto the retained modes, are bounded in path norm by $\sqrt{T}\norm{B_\delta}\norm{(I-P)v}_{L^2(0,T;H)}$. Hence, for $\theta>0$ and each predictable control of almost surely finite energy,
\[
\mathcal Z_\delta(\sqrt\theta\,\mathbf W+K(v))(t)
=\sqrt\theta\, Z_\delta(t)+\int_0^t S_\delta(t-s)B_\delta v(s)\,ds
\quad\text{almost surely}.
\]
Let $\theta_\epsilon=\lambda_\epsilon^{-2}$. Define $\mathcal G_h^\epsilon(w)$ by solving the mild fluctuation equation with initial term $S_{\delta_\epsilon}(t)h$, drift quotient as in \eqref{eq:Xmild}, and additive term $\mathcal Z_{\delta_\epsilon}(w)$. The map from the additive term to the solution is continuous by the Lipschitz bound and Gronwall's inequality, so $\mathcal G_h^\epsilon$ is Borel. In particular,
\begin{equation}\label{eq:coordinate-shift}
X_h^{\epsilon,v}=\mathcal G_h^\epsilon(\sqrt{\theta_\epsilon}\,\mathbf W+K(v))
\quad\text{almost surely}.
\end{equation}
We use $X_h^\epsilon=X_h^{\epsilon,0}$, with $X_0^\epsilon=X^\epsilon$.

The coordinate derivatives of $K(v)$ determine $v$ uniquely. On $S_N$, weak convergence implies pointwise convergence of each coordinate integral. The uniform increment bound $\sqrt{N}|t-s|^{1/2}$ then gives uniform convergence of each coordinate, so $K$ is continuous on $S_N$. The weak ball is compact and metrizable, so $K:S_N\to K(S_N)$ is a homeomorphism and its image is closed in $\mathcal W$. Define $\mathcal G_h^0(K(v))=\JJ z^{h,v}$ on $\bigcup_{N\ge1}K(S_N)$ and set it equal to the zero path elsewhere. By Lemma \ref{lem:controlled} and $z^{h,v}=z^{h,0}+z^v$, this definition is continuous on each $K(S_N)$ and yields a Borel map on $\mathcal W$. In particular, $\mathcal G_h^0(K(S_N))$ is compact.

In applying \cite[Theorem~6]{BudhirajaDupuisMaroulas2008}, the parameter for fixed initial data is a singleton and the noise scale is $\sqrt{\theta_\epsilon}$. To handle arbitrary schedules, start with any sequence $\epsilon_j\to0$ and pass to a subsequence for which $\theta_{\epsilon_j}$ strictly decreases to zero. The criterion applies directly to this sequence, with the maps $\mathcal G_0^{\epsilon_j}$ and noise scales $\sqrt{\theta_{\epsilon_j}}$; the estimates below hold uniformly, so the Laplace limit holds along the subsequence. Since the original sequence was arbitrary, the limit holds along it.

\begin{proof}[Proof of Theorem \ref{thm:mdp}]
Let $v_\epsilon$ be predictable controls taking values in $S_N$ that converge in distribution on the weak ball to $v$. By \eqref{eq:uniform-error} with $h=0$,
\[
\EE\norm{X^{\epsilon,v_\epsilon}-\JJ z^{v_\epsilon}}_{\cC([0,T];H)}
\le C\left((1+\sqrt N)\delta_\epsilon
+(1+N)r_\epsilon+\lambda_\epsilon^{-1}\right)\longrightarrow0 .
\]
Continuity of the skeleton on $S_N$ gives $\JJ z^{v_\epsilon}\Rightarrow\JJ z^v$. The estimate, Slutsky's theorem and \eqref{eq:coordinate-shift} yield the controlled convergence to $\mathcal G_0^0(K(v))$. The compactness condition was verified above, and the initial parameter is fixed. The weak-convergence theorem gives the Laplace principle with rate \eqref{eq:rate}.

For $a\ge0$, let $h_j$ belong to the sublevel set $\{I\le a\}$. Choose $v_j$ with $\JJ z^{v_j}=h_j$ and energy cost at most $a+1/j$. Along a subsequence, $v_j$ converges weakly in $L^2(0,T;H)$ to some $v$. Continuity on a weak control ball gives $h_j\to\JJ z^v$ in $\cC([0,T];H)$ on this subsequence. By definition, $I(\JJ z^v)\le\frac12\norm{v}_{L^2(0,T;H)}^2$, while weak lower semicontinuity of the norm gives $\frac12\norm{v}_{L^2(0,T;H)}^2\le\liminf_{j\to\infty}\frac12\norm{v_j}_{L^2(0,T;H)}^2\le a$. Hence $I(\JJ z^v)\le a$, which proves that the sublevel sets are sequentially compact, hence compact. If $h_n\to h$ and $L:=\liminf_{n\to\infty}I(h_n)<\infty$, choose a subsequence with $I(h_{n_k})\le L+\xi$ for all $k$. The preceding argument, applied to this subsequence, gives a further subsequence converging to $h$ with $I(h)\le L+\xi$. Letting $\xi\downarrow0$ yields $I(h)\le L$. Thus $I$ is lower semicontinuous, and the Laplace principle yields the asserted moderate deviation principle.
\end{proof}

\begin{proof}[Proof of Theorem \ref{thm:quantitative-laplace}]
Both Laplace functionals change by the same constant when a constant is added to $F$. We may assume $0\le F\le M_F:=\operatorname{osc}(F)$. Write $L_F=\operatorname{Lip}(F)$ and
\[
J_\epsilon(v)=\EE\left[\frac12\int_0^T\norm{v(s)}_H^2\,ds+F(X^{\epsilon,v})\right].
\]
Apply the coordinate variational representation \cite[Theorem~2]{BudhirajaDupuisMaroulas2008} to $\theta_\epsilon^{-1}F(\mathcal G_0^\epsilon(\sqrt{\theta_\epsilon}\,\mathbf W))$ and multiply the resulting identity by $\theta_\epsilon$. Since $\theta_\epsilon=\lambda_\epsilon^{-2}$, after writing the representation control as $\theta_\epsilon^{-1/2}v$ we obtain
\[
\Lambda_\epsilon(F)
=\inf_v\mathbb E\left[
F\bigl(\mathcal G_0^\epsilon(\sqrt{\theta_\epsilon}\,\mathbf W+K(v))\bigr)
+\frac12\int_0^T\norm{v(s)}_H^2\,ds
\right].
\]
Using \eqref{eq:coordinate-shift} and the definition of $J_\epsilon$, we obtain $\Lambda_\epsilon(F)=\inf_v J_\epsilon(v)$ over predictable controls of finite expected energy. Controls with infinite expected energy have infinite cost because the control-energy term is infinite. By \eqref{eq:uniform-error} with $h=0$,
\begin{equation}\label{eq:laplace-control-error}
\left|J_\epsilon(v)-\EE\left[\frac12\norm{v}_{L^2(0,T;H)}^2+F(\JJ z^v)\right]\right|
\le C L_F(1+\mathcal E(v))\rho_\epsilon.
\end{equation}

For $0<\zeta\le1$, choose a control $v_\zeta$ with $J_\epsilon(v_\zeta)\le\Lambda_\epsilon(F)+\zeta$. Comparison with the zero control gives $\Lambda_\epsilon(F)\le M_F$, and $F\ge0$ implies $\mathcal E(v_\zeta)\le2(M_F+\zeta)$. For almost every sample point, $v_\zeta(\cdot,\omega)$ is an admissible deterministic control in the infimum defining $\Lambda(F)$. Consequently \eqref{eq:laplace-control-error} gives
\[
\Lambda_\epsilon(F)+\zeta\ge\Lambda(F)-C L_F(1+2M_F+2\zeta)\rho_\epsilon .
\]
For the reverse inequality choose a deterministic control $w_\zeta$ within $\zeta$ of $\Lambda(F)$. Again $\norm{w_\zeta}_{L^2(0,T;H)}^2\le2(M_F+\zeta)$, by comparison with the zero control. Taking $v=w_\zeta$ in \eqref{eq:laplace-control-error} gives
\[
\Lambda_\epsilon(F)\le J_\epsilon(w_\zeta)
\le\Lambda(F)+\zeta+C L_F(1+2M_F+2\zeta)\rho_\epsilon .
\]
Let $\zeta\downarrow0$ in both bounds.
\end{proof}

\begin{proof}[Proof of Theorem \ref{thm:action-convergence}]
Write $G_\delta v=y^{\delta,v}$ and $Gv=\JJ z^v$. Averaging \eqref{eq:prelimit-skeleton} and using \eqref{eq:semigroup}--\eqref{eq:noise-intertwining} shows that $\mathcal A y^{\delta,v}$ solves \eqref{eq:skeleton} with control $v$. Uniqueness gives the exact identity
\begin{equation}\label{eq:action-average}
\mathcal A y^{\delta,v}=z^v,\qquad \PP y^{\delta,v}=Gv.
\end{equation}
If $G_\delta v=h$, then $Gv=\PP h$ by \eqref{eq:action-average}. Taking the infimum of the control energy gives $I(\PP h)\le I_\delta(h)$. Conversely, for $h=\PP h$ and $Gv=h$, the projected control $\PP v$ produces $G_\delta(\PP v)=h$. Indeed, its transverse forcing is zero, and multiplication by $b'(\JJ\bar u)$ preserves $\PP H$. The energy of $\PP v$ is no larger than that of $v$. Taking the infimum gives $I_\delta(h)\le I(h)$ on the graph subspace and hence \eqref{eq:action-projection}.

If $h_n\to h$ in $\cC([0,T];H)$ and $\delta_n\to0$, lower semicontinuity of $I$ and continuity of $\PP$ give
\[
I(\PP h)\le\liminf_{n\to\infty} I(\PP h_n)\le\liminf_{n\to\infty}I_{\delta_n}(h_n).
\]
To identify the transverse limit and show relative compactness, write $q^{\delta,v}=(I-\PP)y^{\delta,v}$ and $L_b=\norm{b'}_\infty$. Its mild equation is
\[
q^{\delta,v}(t)=\int_0^t S_\delta(t-s)
\left[b'(\JJ\bar u(s))q^{\delta,v}(s)+B_\delta(I-\PP)v(s)\right]ds .
\]
By \eqref{eq:transverse},
\[
\norm{q^{\delta,v}}_{\cC([0,T];H)}
\le c\delta\left(L_b\sqrt T\norm{q^{\delta,v}}_{\cC([0,T];H)}
+C_\chi\norm{v}_{L^2(0,T;H)}\right),
\qquad c=(\sqrt 2\,\pi)^{-1}.
\]
Choose $0<\delta_0\le1$ so that $c\delta_0L_b\sqrt T\le\tfrac12$. For $0<\delta\le\delta_0$, absorption and the infimum over controls with $G_\delta v=h$ yield
\begin{equation}\label{eq:action-map-error}
\norm{(I-\PP)h}_{\cC([0,T];H)}
\le 2c C_\chi\,\delta\sqrt{2I_\delta(h)}
\qquad\text{if }I_\delta(h)<\infty .
\end{equation}
For a convergent sequence with finite liminf of the actions, use \eqref{eq:action-map-error} along a subsequence attaining that liminf. It gives $h=\PP h$, completing the liminf inequality. When $I(h)<\infty$, $h=\PP h$ and the constant sequence $h_n=h$ has $I_{\delta_n}(h_n)=I(h)$. When $I(h)=+\infty$, the limsup inequality for that sequence holds in the extended real sense.

Finally, if the actions $I_{\delta_n}(h_n)$ are bounded, \eqref{eq:action-projection} puts $\PP h_n$ in a compact sublevel set of $I$. Estimate \eqref{eq:action-map-error} shows that $\norm{h_n-\PP h_n}_{\cC([0,T];H)}\to0$. This proves relative compactness and gives the graph-valued limit property.
\end{proof}

\begin{proof}[Proof of Theorem \ref{thm:ill-prepared}]
For controls with $\int_0^T\norm{v(s)}_H^2\,ds\le N$ almost surely, $\mathcal E(v)\le N$. The transverse semigroup bound and \eqref{eq:uniform-error} give
\begin{equation}\label{eq:ill-prepared-controlled-error}
\begin{aligned}
&\EE\norm{X_h^{\epsilon,v}-\JJ z^{h,v}}_{\cC([\tau,T];H)}\\
&\quad\le C_{h,N}\bigl(\delta_\epsilon+r_\epsilon+\lambda_\epsilon^{-1}\bigr)
+e^{-\pi^2\tau/\delta_\epsilon^2}\norm{(I-\PP)h}_H.
\end{aligned}
\end{equation}
Here the averaged initial term is included in $z^{h,v}$, and the exponential term comes from the transverse initial term.

For the restricted process, compose $\mathcal G_h^\epsilon$ and $\mathcal G_h^0$ with restriction to $[\tau,T]$. For the process with the transverse initial term removed, subtract $S_{\delta_\epsilon}(\cdot)(I-\PP)h$ from the prelimit map and use $\mathcal G_h^0$ as the limit map. These are Borel maps on the same coordinate space, and the limit maps have compact images of each $K(S_N)$. If $v_\epsilon\Rightarrow v$ in the weak ball, then $G_h(v_\epsilon)\Rightarrow G_h(v)$ for $G_h(v)=(\JJ z^{h,v})|_{[\tau,T]}$. By \eqref{eq:ill-prepared-controlled-error} and \eqref{eq:coordinate-shift}, the restricted controlled fluctuation has this same limit. For the process with the transverse initial term removed, \eqref{eq:uniform-error} gives the corresponding convergence to $\JJ z^{h,v}$ on $[0,T]$. The two pairs of maps therefore satisfy the controlled convergence condition of \cite[Theorem~6]{BudhirajaDupuisMaroulas2008}.

For $a\ge0$, let $g_n$ satisfy $I_\tau^h(g_n)\le a$. Choose $v_n$ with $g_n=G_h(v_n)$ and $\frac12\norm{v_n}_{L^2}^2\le a+1/n$. Along a subsequence $v_n$ converges weakly in $L^2(0,T;H)$ to a control $v$. Then $g_n\to G_h(v)$ in $\cC([\tau,T];H)$ and $I_\tau^h(G_h(v))\le\frac12\norm{v}_{L^2}^2\le a$. Thus the sublevel set is compact, and lower semicontinuity follows by the same subsequence argument as in the proof of Theorem \ref{thm:mdp}. The weak-convergence criterion gives the Laplace principle and the asserted moderate deviation principle. Applying the same argument on $[0,T]$ with the unrestricted skeleton proves goodness of $I_0^h$ and the moderate deviation principle for the centered process.
\end{proof}

\section{Discussion and extensions}

The projection inequality \eqref{eq:action-projection} shows that averaging cannot increase the action and that the two costs agree exactly on lifted graph paths. Estimate \eqref{eq:action-map-error} bounds the transverse part on action sublevel sets. Thus along any sequence $\delta_n\to0$, paths with uniformly bounded actions have norm-convergent subsequences, and each limit point is graph-valued. A finite-rate graph path is its own recovery sequence.

The quantitative Laplace bound follows directly from expected control energy. A near-minimizer of the variational formula for a bounded payoff has expected energy bounded by twice the payoff oscillation, up to the minimizing error. The same-control estimate is linear in this expected energy, which yields the order $\delta_\epsilon+r_\epsilon+\lambda_\epsilon^{-1}$.

For logarithmic multipliers, $\gamma=\tfrac12$ is the boundary for an $H$-valued convolution even at a single positive time. Above this boundary the path norm of the transverse convolution is of order $\delta^{1/2}[\log(e+\delta^{-1})]^{1/2-\gamma}$, as quantified in \eqref{eq:log-transverse-stochastic}. For power-law multipliers, the factorization argument gives $\delta^{1/2+\eta}$ for each $\eta<\beta$. The deterministic control and drift bounds rely on the transverse gap, while the projected stochastic convolution has a nonvanishing law and enters the controlled comparison with the coefficient $\lambda_\epsilon^{-1}$.

The exact deterministic centering and the transverse gap use the product structure. Extending the result to a channel with a two-dimensional vertex chamber would require controlling the deterministic centering error at the moderate scale and estimating the noise and controls on the varying state spaces. A dissipative polynomial reaction would require uniform moment estimates for the nonlinear remainder in place of the global Lipschitz estimates used here.

\section*{Declaration of competing interest}

The authors declare that they have no known competing financial interests or personal relationships that could have appeared to influence the work reported in this article.

\section*{Data availability}

No datasets were generated or analyzed in this theoretical study.

\section*{Declaration of generative AI and AI-assisted technologies in the manuscript preparation process}
During the preparation of this manuscript, the AI tool DeepSeek was used for grammar correction, language polishing, and a basic overall check. The authors subsequently reviewed and revised the content as needed and take full responsibility for the final version of the manuscript.


\begin{thebibliography}{99}

\bibitem{BudhirajaDupuisMaroulas2008}
A.~Budhiraja, P.~Dupuis, and V.~Maroulas.
\newblock Large deviations for infinite dimensional stochastic dynamical systems.
\newblock \emph{The Annals of Probability}, 36(4):1390--1420, 2008.
\newblock doi:\href{https://doi.org/10.1214/07-AOP362}{10.1214/07-AOP362}.

\bibitem{CerraiFreidlin2017}
S.~Cerrai and M.~Freidlin.
\newblock SPDEs on narrow domains and on graphs: An asymptotic approach.
\newblock \emph{Annales de l'Institut Henri Poincar\'e Probabilit\'es et Statistiques}, 53(2):865--899, 2017.
\newblock doi:\href{https://doi.org/10.1214/16-AIHP740}{10.1214/16-AIHP740}.

\bibitem{CerraiHsu2026}
S.~Cerrai and W.-T.~Hsu.
\newblock SPDEs on narrow channels and graphs: Convergence and large deviations in case of non smooth noise.
\newblock \emph{Rend. Lincei Mat. Appl.}, 37(1/2):143--173, 2026.
\newblock doi:\href{https://doi.org/10.4171/RLM/1072}{10.4171/RLM/1072}.

\bibitem{CsakiCsorgoShao1992}
E.~Cs\'aki, M.~Cs\"org\H{o}, and Q.-M.~Shao.
\newblock Fernique type inequalities and moduli of continuity for $\ell^2$-valued Ornstein--Uhlenbeck processes.
\newblock \emph{Ann. Inst. H. Poincar\'e Probab. Statist.}, 28(4):479--517, 1992.

\bibitem{CuiSheng2025}
J.~Cui and D.~Sheng.
\newblock Large and moderate deviation principles for stochastic partial differential equation on graph.
\newblock arXiv:2509.05622 [math.PR], 2025.

\bibitem{DaPratoZabczyk2014}
G.~Da~Prato and J.~Zabczyk.
\newblock \emph{Stochastic Equations in Infinite Dimensions}.
\newblock Encyclopedia of Mathematics and its Applications, second edition, Cambridge University Press, 2014.

\bibitem{GasteratosSalinsSpiliopoulos2023}
I.~Gasteratos, M.~Salins, and K.~Spiliopoulos.
\newblock Moderate deviations for systems of slow-fast stochastic reaction-diffusion equations.
\newblock \emph{Stochastics and Partial Differential Equations: Analysis and Computations}, 11(2):503--598, 2023.
\newblock doi:10.1007/s40072-022-00236-y.

\bibitem{GasteratosSalinsSpiliopoulos2024}
I.~Gasteratos, M.~Salins, and K.~Spiliopoulos.
\newblock Importance sampling for stochastic reaction-diffusion equations in the moderate deviation regime.
\newblock \emph{Stochastics and Partial Differential Equations: Analysis and Computations}, 12(4):2081--2150, 2024.
\newblock doi:10.1007/s40072-023-00320-x.

\bibitem{Ledoux2001}
M.~Ledoux.
\newblock \emph{The Concentration of Measure Phenomenon}.
\newblock Mathematical Surveys and Monographs, vol.~89, American Mathematical Society, Providence, RI, 2001.

\bibitem{WangZhang2015}
R.~Wang and T.~Zhang.
\newblock Moderate deviations for stochastic reaction-diffusion equations with multiplicative noise.
\newblock \emph{Potential Analysis}, 42(1):99--113, 2015.
\newblock doi:10.1007/s11118-014-9425-6.

\end{thebibliography}
\end{document}